\documentclass[11pt]{article}
\usepackage[a4paper,margin=1in]{geometry}
\usepackage{amsmath,amssymb,amsthm,mathtools}
\usepackage{enumitem}
\usepackage{microtype}
\usepackage{hyperref}
\usepackage{mathrsfs}
\usepackage{tikz}
\usepackage[none]{hyphenat}
\usetikzlibrary{arrows.meta,positioning}
\numberwithin{equation}{section}

\newtheorem{theorem}{Theorem}[section]
\newtheorem{conjecture}[theorem]{Conjecture}
\newtheorem{proposition}[theorem]{Proposition}
\newtheorem{lemma}[theorem]{Lemma}
\newtheorem{corollary}[theorem]{Corollary}
\theoremstyle{definition}

\theoremstyle{remark}

\newcommand{\NN}{\mathcal{N}}
\newcommand{\D}{\mathcal{D}}
\newcommand{\W}{\mathcal{W}}
\newcommand{\T}{\mathcal{T}}
\newcommand{\nr}{\mathop{\mathsf{nr}}}
\newcommand{\sn}{\mathop{\mathsf{sn}}\nolimits}
\newcommand{\dd}{\mathop{\mathsf{d}}\nolimits}
\newcommand{\cp}{\mathop{\mathsf{cp}}}
\newcommand{\sns}{\mathop{\mathsf{sns}}}
\newcommand{\mcr}{\mathop{\mathsf{mcr}}}
\newcommand{\lmc}{\mathop{\mathsf{lmc}}}
\newcommand{\lrcr}{\mathop{\mathsf{lrcr}}}
\newcommand{\pkh}{\mathop{\mathsf{pk}}_r\nolimits}
\newcommand{\udu}{\mathop{\mathsf{udu}}}
\newcommand{\h}{\mathop{\mathsf{h}}}
\newcommand{\area}{\mathop{\mathsf{area}}}
\newcommand{\dinv}{\mathop{\mathsf{dinv}}}
\newcommand{\bounce}{\mathop{\mathsf{bounce}}}
\newcommand{\pk}{\mathop{\mathsf{pk}}\nolimits}
\newcommand{\dep}{\mathop{\mathsf{dep}}}
\newcommand{\ret}{\mathop{\mathsf{ret}}}
\newcommand{\lev}{\mathop{\mathsf{lev}}}
\newcommand{\rcomp}{\mathop{\mathsf{rcomp}}}

\newcommand{\pns}{\mathop{\mathsf{pns}}}

\newcommand{\leaf}{\mathop{\mathsf{leaf}}\nolimits}
\newcommand{\rdeg}{\mathop{\mathsf{rdeg}}}
\newcommand{\nrl}{\mathop{\mathsf{nrl}}}
\newcommand{\deps}
{\mathop{\mathsf{deps}}}
\newcommand{\gap}{\mathop{\mathsf{gap}}}
\newcommand{\nnr}{\mathop{\mathsf{nnr}}}

\newcommand{\rev}{\operatorname{rev}}

\begin{document}
\begin{center}
{\large\bfseries An equidistribution conjecture and refined
\(q,t\)-Catalan numbers on nonnesting matchings}
\end{center}

\begin{center}
Shuzhen Lv$^{a}$ and Philip B. Zhang$^{b^*}$
\\[6pt]


$^{a,b}$College of Mathematical Sciences \& Institute of Mathematics and Interdisciplinary Sciences, Tianjin Normal University, \\ Tianjin  300387, P. R. China\\[6pt]

Email:  $^{a}${\tt  lvshuzhenlsz@yeah.net},
           $^{b}${\tt zhang@tjnu.edu.cn}
\end{center}

\begin{abstract}
We prove a conjecture of Lv, Kitaev, and Zhang on the equidistribution of the maximum size \(\nr\) of a noncrossing submatching in a nonnesting matching and the height \(\h\) of a Dyck path. The proof constructs a bijection between these two classes that relates seven statistics. In particular, the crossing-pair statistic \(\cp\), together with the suffix noncrossing sum \(\sns\) or the prefix noncrossing sum \(\pns\), yields two nonnesting-matching interpretations of the \(q,t\)-Catalan numbers. We further derive an explicit joint generating function for the seven statistics and enumerate nonnesting matchings by \(\cp\) with prescribed root and level compositions. Finally, we characterize nonnesting matchings with a unique maximum noncrossing submatching in terms of rushed Dyck paths and derive a \(q,t\)-enumeration formula for this class.
\end{abstract}


\medskip


\section{Introduction}

A \emph{matching} on \([2n]=\{1,\ldots,2n\}\) is a partition into \(n\) two-element
blocks, called \emph{arcs}.  We write an arc as \([a,b]\), where \(a<b\), and
call \(a\) and \(b\) its \emph{opener} and \emph{closer}, respectively.  Throughout, we represent a matching by
$M=\{[a_1,b_1],\ldots,[a_n,b_n]\}$, where
$a_1<\cdots<a_n$.
Two arcs \([a,b]\) and \([c,d]\), with \(a<c\), \emph{cross} if
\(a<c<b<d\), \emph{nest} if \(a<c<d<b\), and are \emph{disjoint} if \(b<c\).
A matching is \emph{nonnesting} if it contains no nesting pair, and
\emph{noncrossing} if it contains no crossing pair.  Let \(\NN_n\) denote the
set of nonnesting matchings on \([2n]\).  Both nonnesting and noncrossing
matchings on \([2n]\) are counted by the Catalan number
\(C_n=\frac{1}{n+1}\binom{2n}{n}\); see \cite{ChenDengDuStanleyYan,StanleyEC2}.

Chen, Deng, Du, Stanley, and Yan \cite{ChenDengDuStanleyYan} proved that the
maximum size of a family of pairwise crossing arcs and the maximum size of a
family of pairwise nesting arcs have a symmetric joint distribution over all
matchings.  Lv, Kitaev, and Zhang \cite{LvKitaevZhang} studied five Catalan
classes of pattern-avoiding Stoimenow matchings and related statistics on
nonnesting matchings to statistics on Dyck paths and other Catalan families.

We recall a related statistic from~\cite{LvKitaevZhang}.
For \(M\in\NN_n\), let \(\nr(M)\) be the maximum number
of arcs in a noncrossing submatching of \(M\), and let
\(\nnr(M)\) be the number of such maximum noncrossing
submatchings.

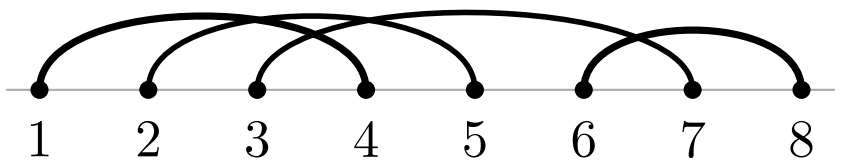
\begin{figure}[htbp]
\centering
\begin{tikzpicture}[x=0.72cm,y=0.62cm,line cap=round,line join=round]
  \draw[gray!65] (0.7,0)--(8.3,0);
  \foreach \x in {1,...,8}
    \fill (\x,0) circle (1.7pt);

  \draw[line width=1.35pt]
    (1,0) .. controls (1,1.05) and (4,1.05) .. (4,0);
  \draw[line width=1.05pt]
    (2,0) .. controls (2,1.05) and (5,1.05) .. (5,0);
  \draw[line width=1.05pt]
    (3,0) .. controls (3,1.15) and (7,1.05) .. (7,0);
  \draw[line width=1.35pt]
    (6,0) .. controls (6,0.85) and (8,0.85) .. (8,0);

  \foreach \x in {1,...,8}
    \node[below=2pt] at (\x,0) {\small \x};
\end{tikzpicture}
\caption{The nonnesting matching
\(M=\{[1,4],[2,5],[3,7],[6,8]\}\).}
\label{fig:matching}
\end{figure}

For instance, for the matching \(M=\{[1,4],[2,5],[3,7],[6,8]\}\)
shown in Figure~\ref{fig:matching}, we have
\(\nr(M)=2\) and \(\nnr(M)=2\).
Lv, Kitaev, and Zhang~\cite{LvKitaevZhang} proved that the maximum number of
pairwise crossing arcs on \(\NN_n\) is equidistributed with the height on
Dyck paths, and posed the following conjecture.

\begin{figure}[htbp]
\centering
\begin{tikzpicture}[x=.50cm,y=.50cm,
  baseline=(current bounding box.center)]
  \path[use as bounding box] (-.8,-.6) rectangle (10.55,3.65);

  \foreach \x/\y in {2/1,3/2,4/1,6/1}{
    \filldraw[fill=black!15,draw=black!30,line width=.3pt]
      ({\x-1},\y)--(\x,{\y-1})
      --({\x+1},\y)--(\x,{\y+1})--cycle;
  }

  \draw[black!45,line width=.35pt] (0,0)--(10,0);
  \draw[densely dotted,black!65,line width=.45pt] (0,3)--(10,3);

  \draw[black!65,line width=1.2pt,line join=round]
    (0,0)--(1,1)--(2,2)--(3,3)--(4,2)--(5,1)
    --(6,2)--(7,1)--(8,0)--(9,1)--(10,0);

  \foreach \x in {0,8,10}{
    \fill (\x,0) circle (1.35pt);
  }

  \node[left,font=\small,inner sep=3pt] at (0,1) {$1$};
  \node[left,font=\small,inner sep=3pt] at (0,2) {$2$};
  \node[left,font=\small,inner sep=3pt] at (0,3) {$3$};

  \foreach \x/\y/\i in
    {.5/.5/0,1.5/1.5/1,2.5/2.5/2,5.5/1.5/1,8.5/.5/0}{
    \node[above left,inner sep=1.7pt,font=\scriptsize]
      at (\x,\y) {$\i$};
  }
\end{tikzpicture}
\caption{The Dyck path \(\nu=UUUDDUDDUD\).}
\label{fig:dyck}
\end{figure}
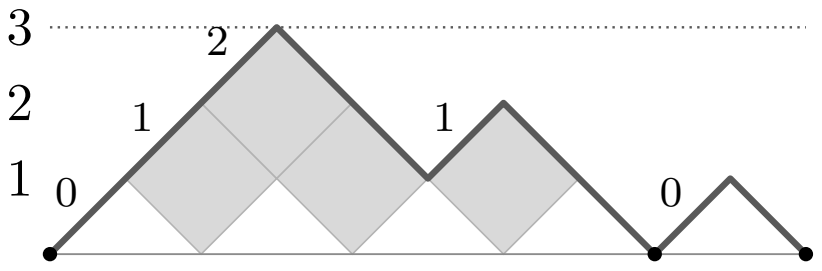

\begin{conjecture}[Lv--Kitaev--Zhang \cite{LvKitaevZhang}]\label{conj-Lv}
For every \(n\geq 0\),
\[
 \sum_{M\in\NN_n}x^{
\nr(M)}
 =\sum_{
\nu\in\D_n}x^{\h(
\nu)}.
\]
\end{conjecture}
\noindent
Here \(\D_n\) is the set of \emph{Dyck paths} of semilength \(n\), and \(\h(
\nu)\)
denotes the maximum \emph{height} of \(
\nu\).  We use \(U=(1,1)\) and \(D=(1,-1)\)
for the \emph{up-steps} and \emph{down-steps}.  For example, the path
\(
\nu=UUUDDUDDUD\) shown in Figure~\ref{fig:dyck} has \(\h(\nu)=3\).
 Kreweras~\cite{Kreweras1970} and de Bruijn, Knuth, and Rice~\cite{deBruijnKnuthRice} gave the generating function for the height distribution on Dyck paths:
\[
  \sum_{n\ge 0}\Bigl(\sum_{\nu\in\D_n} x^{\h(\nu)}\Bigr) z^n
  = 1 + \sum_{k\ge 1} \frac{(xz)^k}{f_k(z)\,f_{k+1}(z)},
\]
where \(f_k(z) = \sum_{i=0}^{\lfloor k/2 \rfloor} \binom{k-i}{i}(-z)^i\) is the \(k\)-th Fibonacci-type polynomial.

We now define the matching statistics that will be transported by our
bijection.  For \(1\leq s\leq n+1\), let
\[
 M_{\geq s}=\{[a_i,b_i]:s\leq i\leq n\},
\]
and let \(F_M(s)\) be the maximum number of pairwise disjoint arcs in
\(M_{\geq s}\).  Thus \(F_M(1)=
\nr(M)\) and \(F_M(n+1)=0\).  Define the
\emph{suffix noncrossing sum}
\[
 \sns(M)=\sum_{s=1}^n\bigl(F_M(s)-1\bigr).
\]
For \(r\geq1\), let \(\sn_r(M)\) count the indices \(i\in[n]\) for which
\(F_M(i)=r\) and either \(i=1\) or \(a_i=a_{i-1}+1\).
Similarly, for $0\le s\le n$, let
$M_{\le s}=\{[a_i,b_i]:1\le i\le s\}$, and let $G_M(s)$ be the
maximum number of pairwise disjoint arcs in $M_{\le s}$.
Thus $G_M(0)=0$ and $G_M(n)=\nr(M)$. Define the
\emph{prefix noncrossing sum} by
\[
\pns(M)=\sum_{s=1}^n\bigl(G_M(s)-1\bigr).
\]
A \emph{maximal crossing} is an inclusion-maximal set of pairwise crossing
arcs.  We order maximal crossings by their first openers from left to right.
A \emph{double crossing} \cite{EriksenSjostrand} consists of two crossing arcs
of the form \([a,b]\) and \([a+1,b+1]\).  We consider the following
statistics:
\begin{itemize}[leftmargin=2em]
 \item \(\cp(M)\): the number of unordered pairs of crossing arcs;
 \item \(\mcr(M)\): the number of maximal crossings;
 \item \(\lmc(M)\): the size of the last maximal crossing;
 \item \(\lrcr(M)\): the number of double crossings;
\end{itemize}
For instance, for $M=\{[1,4],[2,5],[3,7],[6,8]\}$ in Figure~\ref{fig:matching}, we have $(F_M(i))_{i=1}^4
=(2,2,1,1)$, so $\sns(M)=2$, $\sn_1(M)=1$,
and $\sn_2(M)=2$. Moreover,
$(G_M(i))_{i=1}^4
=(1,1,1,2)$, so $\pns(M)=1$.
Its two maximal crossings are
$\{[1,4],[2,5],[3,7]\}$ and $\{[3,7],[6,8]\}$, so
$\mcr(M)=\lmc(M)=2$. There are four crossing pairs and only one
double crossing, formed by $[1,4]$ and $[2,5]$, so $\cp(M)=4$ and $\lrcr(M)=1$.

For comparison, we recall several statistics on Dyck paths.  A \emph{peak}
is an up-step immediately followed by a down-step; its height is the height
reached by its up-step.  Write \(\pk(
\nu)\) for the number of peaks,
\(\pkh(
\nu)\) for the number of peaks at height \(r\), \(\ret(
\nu)\) for the
number of down-steps ending at height zero, and \(\udu(
\nu)\) for the number
of consecutive occurrences of \(UDU\), allowing overlaps.  The \emph{area sequence}
\((a_1,\ldots,a_n)\) of \(
\nu\) records the starting heights of its up-steps
in path order.  Set
\[
 \area(
\nu)=\sum_{i=1}^n a_i,\qquad
 \dinv(
\nu)=\#\{(i,j):1\leq i<j\leq n,\ a_i-a_j\in\{0,1\}\}.
\]
The \emph{bounce} of $\nu$ is constructed as follows. Starting
at $(0,0)$, take up-steps until reaching the initial vertex of a
down-step of $\nu$, and then take down-steps to the $x$-axis.
Repeat this procedure from each return to the $x$-axis until
reaching $(2n,0)$. If its successive returns to the $x$-axis are
$(2s_0,0),\ldots,(2s_m,0)$, where
$0=s_0<s_1<\cdots<s_m=n$, the \emph{bounce} statistic is
\[
 \bounce(\nu)=\sum_{r=1}^m(r-1)(s_r-s_{r-1}).
\]
 For the path $\nu=UUUDDUDDUD$ in Figure~\ref{fig:dyck},
the area sequence is $(0,1,2,1,0)$. Its three peaks have heights
$3,2,1$ from left to right, it has two returns to height zero, and it contains no
occurrence of $UDU$. The bounce path returns to the $x$-axis at
$(0,0),(6,0),(8,0)$, and $(10,0)$, giving
$\bounce(\nu)=0\cdot3+1\cdot1+2\cdot1=3$.
Moreover, there are two pairs \(i<j\) with \(a_i=a_j\) and three
with \(a_i=a_j+1\). Thus
$\h(\nu)=3$, $\pk(\nu)=3$,
$(\pk_1(\nu),\pk_2(\nu),\pk_3(\nu))=(1,1,1)$,
$\ret(\nu)=2$, $\udu(\nu)=0$, $\area(\nu)=4$, and
$\dinv(\nu)=5$.

In Section~\ref{sec:bijection}, we construct a composite bijection $\Phi$ between $\NN_n$ and $\D_n$, and in Section~\ref{sec:statistics}, we establish the correspondences between seven statistics on nonnesting matchings and Dyck paths. The following theorem summarizes these correspondences.

\begin{theorem}\label{thm:main-bijection}
For every \(n\geq1\), there is a bijection \(\Phi:M\mapsto\nu\) between
\(\NN_n\) and \(\D_n\) such that, for every \(M\in\NN_n\) and \(r\geq1\),
\begin{align}\label{eq-seven-statistic}
(&\nr(M),\sns(M),\sn_r(M),\mcr(M),
\lmc(M),\lrcr(M),\cp(M))\notag\\
&\qquad=(\h(\nu),\area(\nu),\pk_r(\nu),
n+1-\pk(\nu),\ret(\nu),\udu(\nu),\dinv(\nu)).
\end{align}
\end{theorem}

The pairs $(\cp,\sns)$ and $(\cp,\pns)$ give a
nonnesting matching interpretation of the $q,t$-Catalan numbers.
Garsia and Haiman~\cite{GarsiaHaiman} introduced the $q,t$-Catalan
polynomials $C_n(q,t)$. The specialization $C_n(q,1)$ enumerates
Dyck paths of semilength $n$ by area. This led to the search for a second
statistic whose joint distribution with area gives $C_n(q,t)$.
The polynomial $C_n(q,t)$ can be given several interpretations on
Dyck paths. Haglund~\cite{HaglundConjectured} conjectured that $C_n(q,t)$
enumerates Dyck paths by area and bounce. Garsia and
Haglund~\cite{GarsiaHaglund} later proved this conjecture.
An equivalent expression in terms of area and $\dinv$ is
\[
C_n(q,t)
=\sum_{\nu\in\D_n}q^{\area(\nu)}t^{\dinv(\nu)}
=\sum_{\nu\in\D_n}q^{\bounce(\nu)}t^{\area(\nu)};
\]
see \cite{HaglundBook,Loehr}.  The polynomials satisfy
\(C_n(q,t)=C_n(t,q)\) \cite{GarsiaHaiman,Haiman}. 
The two pairs of matching statistics therefore give the following
result.

\begin{theorem}\label{thm:qt}
For every \(n\geq0\),
\begin{align}\label{eq-qt}
\sum_{M\in\NN_n}q^{\cp(M)}t^{\sns(M)}
 =\sum_{M\in\NN_n}q^{\cp(M)}t^{\pns(M)}
 =C_n(q,t).
\end{align}
\end{theorem}

The paper is organized as follows.
In Section~\ref{sec:bijection}, we construct the composite
bijection \(\Phi\) from nonnesting matchings to Dyck paths.
Section~\ref{sec:statistics} establishes the seven statistic
correspondences under \(\Phi\), proves the conjecture of
Lv, Kitaev, and Zhang, and derives the two \(q,t\)-Catalan
interpretations. In Section~\ref{sec:joint}, we derive an explicit formula
for the joint distribution of the seven statistics in
Theorem~\ref{thm:main-bijection} and enumerate
nonnesting matchings by \(\cp\) with prescribed root and
level compositions. In Section~\ref{sec:nnr},
we further investigate the number of maximum noncrossing
submatchings \(\nnr\) and establish a connection with rushed
Dyck paths.

\section{A bijection between nonnesting matchings and Dyck paths}
\label{sec:bijection}

In this section, we construct a composite bijection between nonnesting
matchings and Dyck paths. The construction proceeds via weakly increasing
integer sequences, nondecreasing parking functions, and rooted plane trees.
We describe these in the following three subsections.

\subsection{The bijection \texorpdfstring{\(\Theta\)}{Θ} from nonnesting matchings to Hessenberg functions}
\label{subsec:sequence}

For $n \geq 1$, let $\mathcal{H}_n$ be the set of
\emph{Hessenberg functions} on $[n]$, namely, the weakly increasing
integer sequences $\tau = (\tau_1, \ldots, \tau_n)$ satisfying
$i \leq \tau_i \leq n$ for all $1 \leq i \leq n$.
Hessenberg functions have attracted considerable attention in
combinatorics, particularly because of their connections with
Hessenberg varieties, chromatic quasisymmetric functions, and
natural unit interval orders; see~\cite{BrosnanChow2018,MbirikaTymoczko,ShareshianWachs2016,Tymoczko2006}.

\begin{lemma}\label{lem:Theta}
There is a bijection \(\Theta:\NN_n\longrightarrow\mathcal H_n\).
\end{lemma}

\begin{proof}
For \(M=\{[a_1,b_1],[a_2,b_2],\ldots,[a_n,b_n]\}\in\NN_n\) with
\(n\geq1\), define \(\Theta(M)=\tau=(\tau_1,\ldots,\tau_n)\) by
\(\tau_i=\#\{j\in[n]:a_j\leq b_i\}\) for all \(1\leq i\leq n\).
Since \(b_i>a_i\), we have \(i\leq\tau_i\leq n\).  The closers
satisfy \(b_1<\cdots<b_n\): otherwise, for some \(i<j\) we would
have \(b_i>b_j\), giving the nesting
\(a_i<a_j<b_j<b_i\).  Hence \(\tau\) is weakly increasing, and
therefore \(\tau\in\mathcal H_n\).

To construct \(\Theta^{-1}\), we use the standard correspondence
between Hessenberg functions and Dyck paths~\cite{MbirikaTymoczko}.
For \(\tau\in\mathcal H_n\), the associated Dyck word is
\[
 w(\tau)=
 U^{\tau_1}D\,U^{\tau_2-\tau_1}D\cdots
 U^{\tau_n-\tau_{n-1}}D.
\]
Let \(u_i\) and \(d_i\) be the positions of the \(i\)-th up-step and
the \(i\)-th down-step of \(w(\tau)\), respectively.  Pairing them gives
the nonnesting matching
 $M=\{[u_i,d_i]:1\leq i\leq n\}$.
Exactly \(\tau_i\) openers precede \(d_i\).  This verifies the inverse
construction.
\end{proof}

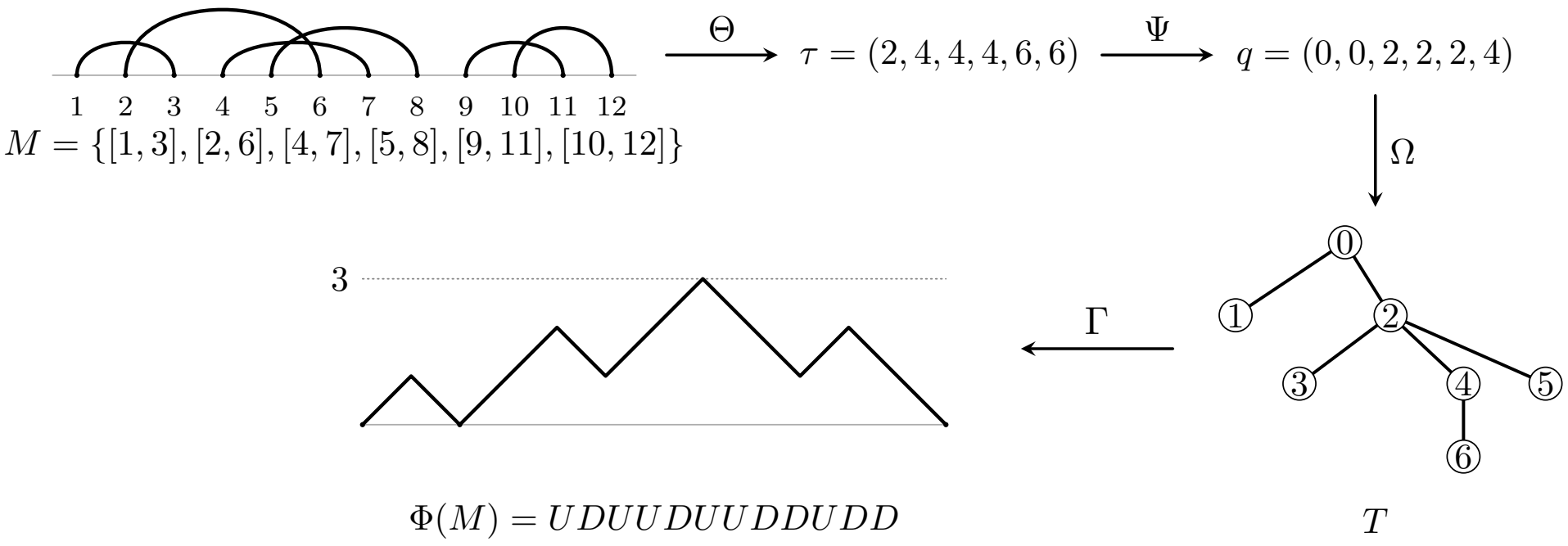
\begin{figure}[ht]
\centering
\resizebox{0.8\textwidth}{!}{%
\begin{tikzpicture}[line cap=round, line join=round, >=stealth]

  \begin{scope}[shift={(0,0.25)}, scale=0.48]
    \draw[gray!65] (0.5,0)--(12.5,0);
    \foreach \x in {1,...,12} \fill (\x,0) circle (1.5pt);

    \draw[line width=1pt] (1,0) .. controls (1,0.9) and (3,0.9) .. (3,0);
    \draw[line width=1pt] (2,0) .. controls (2,1.8) and (6,1.8) .. (6,0);
    \draw[line width=1pt] (4,0) .. controls (4,0.9) and (7,0.9) .. (7,0);
    \draw[line width=1pt] (5,0) .. controls (5,1.3) and (8,1.3) .. (8,0);
    \draw[line width=1pt] (9,0) .. controls (9,0.9) and (11,0.9) .. (11,0);
    \draw[line width=1pt] (10,0) .. controls (10,1.3) and (12,1.3) .. (12,0);

    \foreach \x in {1,...,12}
      \node[below=2pt] at (\x,0) {\scriptsize \x};
  \end{scope}

  \node[font=\small] at (3.12,-0.45)
    {\(M=\{[1,3],[2,6],[4,7],[5,8],[9,11],[10,12]\}\)};

  \draw[->, line width=0.8pt] (6.3,0.45) -- node[above, font=\small] {\(\Theta\)} (7.4,0.45);

  \node[font=\small] at (9.0,0.45) {\(\tau=(2,4,4,4,6,6)\)};

  \draw[->, line width=0.8pt] (10.6,0.45) -- node[above, font=\small] {\(\Psi\)} (11.7,0.45);

  \node[font=\small] at (13.3,0.45) {\(q=(0,0,2,2,2,4)\)};

  \draw[->, line width=0.8pt] (13.3,0.05) -- node[right, font=\small] {\(\Omega\)} (13.3,-1.05);

  \begin{scope}[shift={(13.0,-3.65)}, scale=0.9]
    \draw[line width=0.9pt] (0,2.5)--(-1.2,1.7);
    \draw[line width=0.9pt] (0,2.5)--(0.5,1.7);
    \draw[line width=0.9pt] (0.5,1.7)--(-0.5,0.95);
    \draw[line width=0.9pt] (0.5,1.7)--(1.3,0.95);
    \draw[line width=0.9pt] (0.5,1.7)--(2.2,0.95);
    \draw[line width=0.9pt] (1.3,0.95)--(1.3,0.15);

    \foreach \x/\y/\lab in {
      0/2.5/0,
      -1.2/1.7/1,
      0.5/1.7/2,
      -0.5/0.95/3,
      1.3/0.95/4,
      2.2/0.95/5,
      1.3/0.15/6
    }{
      \draw[fill=white] (\x,\y) circle (0.18);
      \node at (\x,\y) {\small \lab};
    }
  \end{scope}

  \node[font=\small] at (13.3,-4.15) {\(T\)};

  \draw[->, line width=0.8pt] (11.3,-2.45) -- (9.8,-2.45)
    node[midway, above] {\(\Gamma\)};

  \begin{scope}[shift={(3.3,-3.2)}, scale=0.48]
    \draw[gray!65] (0,0)--(12,0);
    \draw[densely dotted,gray] (0,3)--(12,3);

    \draw[line width=1pt]
      (0,0)--(1,1)--(2,0)--(3,1)--(4,2)--(5,1)--(6,2)--
      (7,3)--(8,2)--(9,1)--(10,2)--(11,1)--(12,0);

    \foreach \x/\y in {0/0,2/0,12/0}
      \fill (\x,\y) circle (1.5pt);

    \node[left] at (0,3) {\small 3};
  \end{scope}

  \node[font=\small] at (6.18,-4.15) {\(\Phi(M)=UDUUDUUDDUDD\)};

\end{tikzpicture}%
}
\caption{An example of the bijections \(\Theta, \Psi, \Omega\) and $\Gamma$.}
\label{fig:bijection}
\end{figure}

For example, consider the matching
\(M=\{[1,3],[2,6],[4,7],[5,8],[9,11],[10,12]\}\in\NN_6\)
shown in Figure~\ref{fig:bijection}. Its associated Hessenberg function
is \(\tau=\Theta(M)=(2,4,4,4,6,6)\in\mathcal H_6\), which gives
the Dyck word \(w(\tau)=UUDUUDDDUUDD\).
The up-steps occur at positions \(1,2,4,5,9,10\), and the down-steps
occur at positions \(3,6,7,8,11,12\). Pairing the \(i\)-th up-step
with the \(i\)-th down-step for \(1\leq i\leq6\) recovers \(M\).

\subsection{The bijection \texorpdfstring{\(\Omega\)}{Ω} from nondecreasing parking functions to rooted plane trees}
\label{subsec:tree}

Following~\cite{AyyerJosuatVergesRamassamy}, a
\emph{nondecreasing parking function} of length \(n\) is a weakly
increasing integer sequence \(q=(q_1,\ldots,q_n)\) satisfying
\(0\leq q_1\leq\cdots\leq q_n\) and \(q_j<j\) for \(1\leq j\leq n\).
Such sequences are precisely the weakly increasing inversion
sequences of length \(n\).
Let
\(\W_n\) denote the set of these sequences. For \(\tau\in\mathcal H_n\), define its
\emph{reverse complement} \(\tau^{\mathrm{rc}}=(q_1,\ldots,q_n)\) by
\(q_j=n-\tau_{n+1-j}\) for \(1\leq j\leq n\).
Clearly, the map \(\Psi:\mathcal H_n\to\W_n\) defined by
\(\Psi(\tau)=\tau^{\mathrm{rc}}\) is a bijection.
For instance, for \(\tau=(2,4,4,4,6,6)\), we have \(q=(0,0,2,2,2,4)\).

A \emph{rooted plane tree} is a rooted tree whose children at each
vertex are linearly ordered.  
Its \emph{breadth-first labeling} assigns labels
\(0,1,\ldots,n\) level by level, from left to right, beginning with the
root.  Let \(\T_n\) denote the set of rooted plane trees with \(n\) edges.
We recall the breadth-first bijection obtained by restricting a
bijection of Foata and Riordan~\cite{FoataRiordan} to nondecreasing
parking functions.
\begin{lemma}[Foata--Riordan~\cite{FoataRiordan}]\label{lem-bijection-W-T}
There is a bijection \(\Omega:\W_n\to\T_n\).
\end{lemma}

We briefly describe this bijection.
For \(q=(q_1,\ldots,q_n)\in\W_n\), the tree \(\Omega(q)\)
has root \(0\), and the parent of vertex \(j\) is \(q_j\) for
\(1\leq j\leq n\), with siblings ordered by increasing labels.  Its
natural labels are the breadth-first labels.  Conversely, reading the
parent labels of vertices \(1,\ldots,n\) in a breadth-first labeled
plane tree recovers the corresponding sequence in \(\W_n\).  
For example, the tree \(T=\Omega(q)\) corresponding to
\(q=(0,0,2,2,2,4)\) is shown at the right end of the second row
of Figure~\ref{fig:bijection}.

\subsection{Rooted plane trees and Dyck paths}
\label{subsec:contour}

Let \(\Gamma:\T_n\to\D_n\) be the classical \emph{glove bijection}
between rooted plane trees and Dyck paths; see~\cite{ChenLiShapiro}.
Starting at the root, traverse each edge in both
directions, visiting children from left to right.  Record \(U\) when
moving away from the root and \(D\) when returning to a parent. 
The inverse constructs a tree by creating and entering the next child at
each \(U\), and returning to the parent at each \(D\).  
The second row of Figure~\ref{fig:bijection} illustrates this bijection.

The composite bijection between \(\NN_n\) and \(\D_n\) is defined by
\[
 \Phi:\NN_n\longrightarrow\D_n,\qquad
 \Phi=\Gamma\circ\Omega\circ\Psi\circ\Theta.
\]
Figure~\ref{fig:bijection} illustrates the composite bijection \(\Phi\)
from nonnesting matchings to Dyck paths.

\section{Corresponding statistics between nonnesting matchings and Dyck paths}
\label{sec:statistics}

In the first two subsections, we relate the matching statistics
to statistics on rooted plane trees. In Subsection~\ref{subsec:main-proofs},
we establish the tree--Dyck path correspondences and prove
Theorems~\ref{thm:main-bijection} and~\ref{thm:qt}.
Throughout, for \(M\in\NN_n\) with \(n\geq1\), let
\(\tau=\Theta(M)\), \(q=\Psi(\tau)\), \(T=\Omega(q)\), and
\(\nu=\Gamma(T)=\Phi(M)\). All tree vertices carry the
breadth-first labels \(0,1,\ldots,n\), with root \(0\).

\subsection{Noncrossing submatching statistics \texorpdfstring{$\nr, \sns, \pns$, and $\sn_r$}{nr, sns, pns, and sn\_r}}
\label{subsec:suffix-depths}

The statistics \(\nr\), \(\sns\), and \(\sn_r\) are defined using
the suffix optima \(F_M(s)\), which record the maximum sizes of
noncrossing submatchings in the suffixes of \(M\). We compare
these suffix optima with vertex depths in the corresponding rooted
plane tree, and then interpret \(\sn_r\) as the number of leaves
at depth \(r\). The prefix noncrossing sum \(\pns\) is defined
analogously using the prefix optima \(G_M(s)\).

For $M\in\NN_n$ and $\tau=\Theta(M)$, set $p_0=0$ and define
\[
  p_s = \#\{i\in[n] : b_i < a_s\} = \#\{i\in[n] : \tau_i < s\}
  \qquad (1\le s\le n).
\]
The following lemma then gives recurrence relations for $F_M(s)$ and $G_M(s)$.

\begin{lemma}\label{lem:suffix-rec}
For $M\in\NN_n$ and $1\le s\le n$, we have
\[
\begin{aligned}
F_M(s)&=1+F_M(\tau_s+1),\\
G_M(s)&=1+G_M(p_s).
\end{aligned}
\]
\end{lemma}

\begin{proof}
In $M_{\geq s}$, arc $s$ has the leftmost closer. Choose an optimal disjoint family in $M_{\geq s}$ and let its first arc have index $j\geq s$.
Replacing $[a_j,b_j]$ by $[a_s,b_s]$ preserves disjointness. Indeed, every remaining selected arc lies to the right of $b_j$, and hence to the right of $b_s$. Thus, some optimal family in $M_{\geq s}$ contains $[a_s,b_s]$. The remaining arcs in $M_{\geq s}$ disjoint from arc $s$ are precisely those in $M_{\geq\tau_s+1}$, which yields the first recurrence.

Similarly, in $M_{\leq s}$, arc $s$ has the rightmost opener. Take any collection of disjoint arcs in $M_{\leq s}$ contributing to $G_M(s)$ and let its last arc be $[a_j,b_j]$ with $j \leq s$. Replacing $[a_j,b_j]$ by $[a_s,b_s]$ preserves disjointness. Indeed, every remaining selected arc lies to the left of $a_j$, and hence to the left of $a_s$. Thus, some optimal family in $M_{\leq s}$ contains $[a_s,b_s]$. The remaining arcs in $M_{\leq s}$ disjoint from arc $s$ are precisely those in $M_{\leq p_s}$, which yields the second recurrence.
\end{proof}

For \(T\in\T_n\), let \(\dd_T(j)\) denote the depth of vertex
\(j\), that is, the number of edges on the path from the root to
\(j\). Define
\[
 \dep(T)=\max_{0\leq j\leq n}\dd_T(j)=\dd_T(n),\qquad
 \deps(T)=\sum_{v=1}^n\bigl(\dd_T(v)-1\bigr).
\]
Tree height was studied by de Bruijn, Knuth, and
Rice~\cite{deBruijnKnuthRice}; their convention counts vertices
rather than edges. The statistic \(\deps(T)\) is the total path
length of \(T\) minus \(n\); for path-length enumerations of
ordered trees, see~\cite{WangOrderedTrees}.
We next consider the corresponding recurrence for vertex depths in
the rooted plane tree.

\begin{lemma}\label{lem:depth-rec}
For \(q\in\W_n\) and \(T=\Omega(q)\), the depth of each vertex \(j\) satisfies
\[
\dd_T(j)=1+\dd_T(q_j),\qquad 1\leq j\leq n,
\]
with \(\dd_T(0)=0\).
\end{lemma}

\begin{proof}
Clearly, \(\dd_T(0)=0\).
By the definition of \(\Omega\) in Lemma~\ref{lem-bijection-W-T},
the parent of vertex \(j\) in \(T\) is \(q_j\) for each \(j\in[n]\).
Thus, the depth of \(j\) is one more than that of its parent,
giving the desired recurrence.
\end{proof}

For $M=\{[a_i,b_i]:1\le i\le n\}\in\NN_n$, let $M^*=\{[2n+1-b_i,2n+1-a_i]:1\le i\le n\}$
denote the matching obtained by reversing the vertex order. 
Lemmas~\ref{lem:suffix-rec} and~\ref{lem:depth-rec} yield the
following corollary relating suffix optima to vertex depths.

\begin{corollary}\label{cor:depth-suffix}
For \(M\in\NN_n\), \(T=\Omega(\Psi(\Theta(M)))\) and \(T^*=\Omega(\Psi(\Theta(M^*)))\), we have
\begin{align}
F_M(s)&=\dd_{T}(n+1-s),
&&1\le s\le n+1, \label{eq:F-dep} \\
G_M(s)&=\dd_{T^*}(s),
&&0\le s\le n. \label{eq:G-dep}
\end{align}
Moreover,
\begin{align}\label{eq-nr-sns-pns-tree}
(\nr(M),\sns(M),\pns(M))=(\dep(T),\deps(T),\deps(T^*)).
\end{align}
\end{corollary}

\begin{proof}
First, we have \(F_M(n+1)=0=\dd_T(0)\).
For \(1\leq s\leq n\), by Lemma~\ref{lem:depth-rec} and the
definition of \(\Psi\), we have \(q_{n+1-s}=n-\tau_s\). Hence,
\[
\begin{aligned}
\dd_T(n+1-s)
=1+\dd_T(q_{n+1-s})=1+\dd_T(n-\tau_s)=1+\dd_T(n+1-(\tau_s+1)).
\end{aligned}
\]
Thus, the two quantities satisfy the same recurrence and have
the same initial value. This yields~\eqref{eq:F-dep}. Taking \(s=1\) gives $\nr(M)=\dep(T)$. For \(\sns(M)\), by its definition and
\eqref{eq:F-dep}, we have
\begin{align}
\sns(M)
&=\sum_{s=1}^n (F_M(s)-1) \notag\\
&=\sum_{s=1}^n (\dd_T(n+1-s)-1) \notag\\
&=\sum_{v=1}^n (\dd_T(v)-1)=\deps(T).\label{eq-sns-dep}
\end{align}
For $G_M(s)$, reversing the vertex order sends the arcs in
$M_{\le s}$ to those in $M^*_{\ge n+1-s}$ and preserves
disjointness. Hence
\[
G_M(s)=F_{M^*}(n+1-s)
\qquad (0\le s\le n).
\]
Applying \eqref{eq:F-dep} to $M^*$, we obtain
$G_M(s)=\dd_{T^*}(s)$,
which proves \eqref{eq:G-dep}. Moreover, we obtain
\begin{align*}
\pns(M)=\sum_{s=1}^n(G_M(s)-1)=\sum_{s=1}^n(\dd_{T^*}(s)-1)=\deps(T^*).
\end{align*}
This concludes the proof.
\end{proof}
For \(T\in\T_n\) and \(r\geq1\), let \(\leaf_r(T)=\#\{v\in V(T):v\text{ is a leaf and }\dd_T(v)=r\}\). Dershowitz and Zaks~\cite{DershowitzZaks} counted vertices with a specified level and number of children, including leaves. Via the contour bijection, leaves at depth \(r\) correspond to peaks of height \(r\), whose distribution was examined by Mansour~\cite{Mansour}.

\begin{lemma}\label{lem:snr-tau}
For \(M\in\NN_n\), \(\tau=\Theta(M)\),
\(T=\Omega(\Psi(\tau))\), and \(r\geq1\), we have
\begin{align*}
\sn_r(M)
&=\#\{s:F_M(s)=r,\ s\in[n],\
s-1\notin\{\tau_1,\ldots,\tau_n\}\}=\leaf_r(T).
\end{align*}
\end{lemma}

\begin{proof}
By the definition of \(\tau\), the condition
\(s=1\) or \(a_s=a_{s-1}+1\) is equivalent to
\(s-1\notin\{\tau_1,\ldots,\tau_n\}\).
This gives the first equality.
 Moreover, the definition of \(\Psi\)
gives
\[
s-1\notin\{\tau_1,\ldots,\tau_n\}
\quad\Longleftrightarrow\quad
n+1-s\notin\{q_1,\ldots,q_n\},
\]
where \(q=\Psi(\tau)\). By the definition of \(\Omega\) and~\eqref{eq:F-dep},
the latter condition means that vertex \(n+1-s\) is a leaf
of \(T\). Hence, the second equality holds.
\end{proof}

\subsection{Crossing statistics \texorpdfstring{$\mcr,\lmc,\lrcr$, and $\cp$}{mcr, lmc, lrcr, and cp}}
\label{subsec:crossings-leaves}

The statistics \(\mcr\), \(\lmc\), \(\lrcr\), and \(\cp\) describe
crossing families and crossing pairs in \(M\). We first express
these statistics via \(\Theta\) as statistics of Hessenberg functions,
and then interpret them on the corresponding rooted plane trees
via \(\Psi\) and \(\Omega\).
For \(T\in\T_n\), let \(\leaf(T)\) be its number of leaves and
\(\rdeg(T)\) the number of children of its root. Enumerations by each of
these statistics were given by Dershowitz and
Zaks~\cite{DershowitzZaks}.

\begin{lemma}\label{lem:crossings-tree}
For \(M\in\NN_n\), \(\tau=\Theta(M)\), and
\(T=\Omega(\Psi(\tau))\), we have
\begin{align}
 \mcr(M)&=\#\{\tau_i:i\in[n]\}=n+1-\leaf(T), \label{eq-mcr-leaf}\\
 \lmc(M)&=\#\{i:\tau_i=n, i\in[n]\}=\rdeg(T). \label{eq-lmc-rdeg}
\end{align}
\end{lemma}

\begin{proof}
For \(1\leq i\leq n\), set
\[
C_i=\{[a_j,b_j]:i\leq j\leq\tau_i\}.
\]
The arcs in \(C_i\) form a pairwise crossing family that cannot
be extended to the right. The family \(C_i\) can be extended to
the left if and only if \(i>1\) and \(\tau_{i-1}=\tau_i\).
Conversely, a maximal crossing beginning with \([a_i,b_i]\)
must contain all the arcs in \(C_i\). Hence, maximal crossings
correspond exactly to the maximal constant blocks of \(\tau\).
Consequently, \(\mcr(M)\) is the number of distinct values of
\(\tau\).
Furthermore, the bijection \(\Psi\) gives
\(\#\{\tau_i:i\in[n]\}=\#\{q_i:i\in[n]\}\), where
\(q=\Psi(\tau)\). By the definition of \(\Omega\), the latter
counts the internal vertices of \(T\), namely,
\(n+1-\leaf(T)\).

Similarly, since \(\tau_n=n\), the last maximal crossing has size
\(\#\{i\in[n]:\tau_i=n\}\). The bijection \(\Psi\) gives
\(\#\{i\in[n]:\tau_i=n\}=\#\{i\in[n]:q_i=0\}\).
This counts the children of the root in \(T\), so
\(\lmc(M)=\rdeg(T)\).
\end{proof}

For \(T\in\T_n\), let \(\nrl(T)\) denote the number of leaves
having a following sibling. Reversing the order of the children
at every vertex sends these leaves to the \emph{young leaves}
studied by Chen, Deutsch, and Elizalde~\cite{ChenDeutschElizalde},
namely, leaves that are not the first children of their parents.

\begin{lemma}\label{lem:lrcr-tau}
For \(M\in\NN_n\), \(\tau=\Theta(M)\), and
\(T=\Omega(\Psi(\tau))\), we have
\begin{align*}
\lrcr(M)
&=\#\{i:\tau_i=\tau_{i+1},\
i\in[n-1]\setminus\{\tau_1,\ldots,\tau_n\}\}=\nrl(T).
\end{align*}
\end{lemma}

\begin{proof}
By the definition of \(\Theta\), the condition
\(b_{i+1}=b_i+1\) corresponds to
\(\tau_i=\tau_{i+1}\). Moreover, \(a_{i+1}=a_i+1\)
corresponds to \(i\notin\{\tau_1,\ldots,\tau_n\}\).
This proves the first equality.

Writing \(q=\Psi(\tau)\), the definition of \(\Psi\) gives
\[
\begin{aligned}
&\#\{i\in[n-1]:\tau_i=\tau_{i+1},\
                  i\notin\{\tau_1,\ldots,\tau_n\}\}\\
&\quad=\#\{i\in[n-1]:q_{n-i}=q_{n+1-i},\
                  n-i\notin\{q_1,\ldots,q_n\}\}\\
&\quad=\#\{j\in[n-1]:q_j=q_{j+1},\
                  j\notin\{q_1,\ldots,q_n\}\}.
\end{aligned}
\]
By the definition of \(\Omega\), the last set counts leaves
of \(T\) having a following sibling. Hence, the second
equality follows.
\end{proof}

It remains to consider \(\cp\). For each nonroot vertex \(v\)
of \(T\in\T_n\), let \(p_T(v)\) denote the label of its parent,
and define
\[
 \gap(T)=\#\{(u,v)\in[n]^2:p_T(v)<u<v\}.
\]
The following lemma identifies \(\cp(M)\) with this tree statistic
through a sum determined by the parent labels.

\begin{lemma}\label{lem:cp-tau}
For \(M\in\NN_n\), \(\tau=\Theta(M)\), \(q=\Psi(\tau)\), and
\(T=\Omega(q)\), we have
\[
\cp(M)=\sum_{i=1}^n(\tau_i-i)=\sum_{v=1}^n(v-1-q_v)=\gap(T).
\]
\end{lemma}

\begin{proof}
For \(i<j\), the arcs \([a_i,b_i]\) and \([a_j,b_j]\)
cross if and only if \(a_j<b_i\), which is equivalent to
\(j\leq\tau_i\). Hence, the arcs
\([a_{i+1},b_{i+1}],\ldots,[a_{\tau_i},b_{\tau_i}]\)
lie to the right of \([a_i,b_i]\) and cross it. There are
\(\tau_i-i\) such arcs. Summing over \(i\) gives the first equality.
Moreover, by the definition of \(\Psi\), we also have
\[
\begin{aligned}
\sum_{i=1}^n(\tau_i-i)
&=\sum_{v=1}^n\bigl(\tau_{n+1-v}-(n+1-v)\bigr)\\
&=\sum_{v=1}^n\bigl((n-q_v)-(n+1-v)\bigr)\\
&=\sum_{v=1}^n(v-1-q_v).
\end{aligned}
\]
Since \(T=\Omega(q)\), we have \(p_T(v)=q_v\) for each \(v\in[n]\).
The term \(v-1-q_v\) therefore counts the labels \(u\) such that 
\(p_T(v)< u < v\), so the last sum equals \(\gap(T)\).
\end{proof}

\subsection{Proofs of Theorems~\ref{thm:main-bijection} and~\ref{thm:qt}}
\label{subsec:main-proofs}

We now relate the tree statistics obtained above to Dyck path
statistics under the contour bijection. Together with the preceding
matching--tree identities, these correspondences complete the proof
of Theorem~\ref{thm:main-bijection}.

\begin{lemma}\label{lem-sta-tree-dyck}
For \(T\in\T_n\) with \(n\geq1\), \(r\geq1\), and \(\nu=\Gamma(T)\), we have
\begin{align*}
&\left(\dep(T),\deps(T), \leaf_r(T),\leaf(T),\rdeg(T),\nrl(T),\gap(T)\right)
\\
&\qquad=\left(\h(\nu),\area(\nu),\pk_r(\nu),\pk(\nu),\ret(\nu),\udu(\nu),\dinv(\nu)\right).
\end{align*}
\end{lemma}

\begin{proof}
The first five identities follow directly from the definition
of \(\Gamma\); see~\cite{ChenLiShapiro}.
In particular, an occurrence of \(UDU\) arises precisely when
the traversal enters a leaf, returns to its parent, and then
enters its next sibling. Thus, such occurrences are in
bijection with leaves having a following sibling, giving
\(\nrl(T)=\udu(\nu)\).

Recall that \(\gap(T)\) counts the pairs \((u,v)\) satisfying
\(p_T(v)<u<v\). For such a pair \((u,v)\), there are two cases,
as shown in Figure~\ref{fig:cp-dinv-cases}: either \(u\) lies to the left
of \(v\) at the same depth, or \(u\) lies to the right of
\(p_T(v)\) at the same depth.

\begin{figure}[ht]
\centering
\begin{minipage}{0.45\textwidth}
\centering
\begin{tikzpicture}[scale=0.7,line cap=round,line join=round,
  every node/.style={circle,draw,inner sep=1.3pt}]
  \node[draw=none] at (-1.2,2.55) {\(\vdots\)};
  \node[draw=none] at (1.2,2.55) {\(\vdots\)};

  \node (p2) at (1.2,1.5) {\scriptsize \(p_T(v)\)};

  \node (u) at (-1.6,0.45) {\scriptsize \(u\)};
  \node (v) at (1.6,0.45) {\scriptsize \(v\)};

  \draw (-1.2,2.15)--(u);
  \draw (1.2,2.15)--(p2);
  \draw (p2)--(v);

  \draw[densely dashed,gray] (-2.0,0.45)--(2.0,0.45);

  \node[draw=none,rectangle] at (0,-0.35)
    {\small \(u\) and \(v\) lie at the same depth};
\end{tikzpicture}
\end{minipage}
\hfill
\begin{minipage}{0.45\textwidth}
\centering
\begin{tikzpicture}[scale=0.7,line cap=round,line join=round,
  every node/.style={circle,draw,inner sep=1.3pt}]

  \node (pv) at (-1.3,0.95) {\scriptsize \(p_T(v)\)};
  \node (u)  at (1.3,0.95) {\scriptsize \(u\)};

  \node (v) at (-1.7,-0.25) {\scriptsize \(v\)};

  \draw (-0.9,2.55)--(pv);
  \draw (0.9,2.2)--(u);
  \draw (pv)--(v);

 \node[draw=none] at (0,2.4) {\(\cdots\)};

  \node[draw=none,rectangle] at (0,-0.95)
    {\small \(p_T(v)\) and \(u\) lie at the same depth};
\end{tikzpicture}
\end{minipage}
\caption{The two cases for pairs \((u,v)\) with \(p_T(v)<u<v\).}
\label{fig:cp-dinv-cases}
\end{figure}
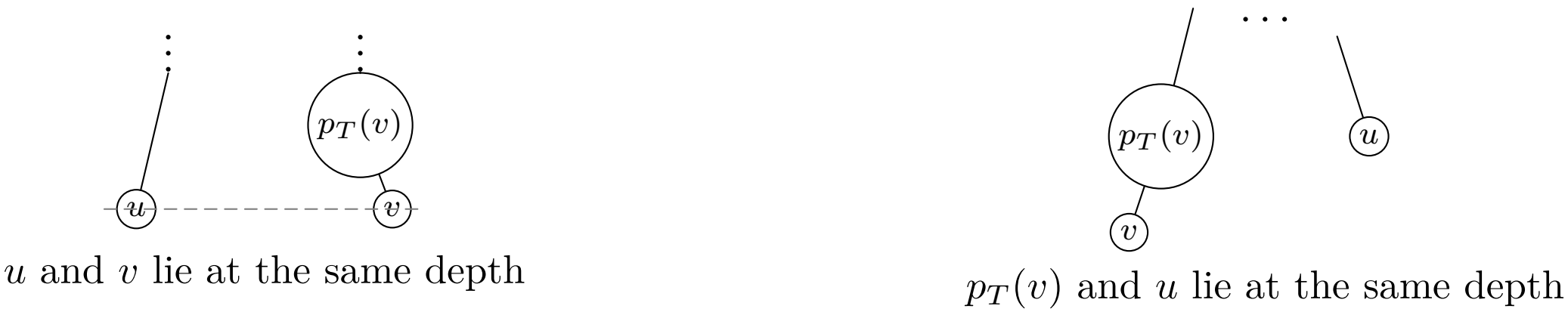
\noindent
 In the first case, the up-step
corresponding to \(u\) precedes that corresponding to \(v\),
and they have the same starting height. In the second case,
the up-step corresponding to \(v\) precedes that corresponding
to \(u\), and its starting height is one greater. Thus, these
two cases correspond respectively to \(a_i-a_j=0\) and
\(a_i-a_j=1\), where \(i<j\), in the area sequence of \(\nu\).
Conversely, a pair of equal area entries corresponds to vertices
\(u<v\) at the same depth, so \(p_T(v)<u<v\). If
\(a_i=a_j+1\) with \(i<j\), let \(v\) and \(u\) be their
respective vertices. Then \(p_T(v)\) and \(u\) have the same depth.
Since the traversal enters \(v\) before \(u\), the parent \(p_T(v)\)
lies strictly to the left of \(u\). Breadth-first labeling therefore
gives \(p_T(v)<u<v\). Each area entry corresponds to a unique
nonroot vertex, so every pair counted by \(\dinv\) arises uniquely
in one of the two cases. Hence, \(\gap(T)=\dinv(\nu)\).
\end{proof}

Based on the statistic correspondences established above, we
proceed to prove Theorems~\ref{thm:main-bijection} and
\ref{thm:qt}.

\begin{proof}[Proof of Theorem~\ref{thm:main-bijection}]
The composite map $\Phi=\Gamma\circ\Omega\circ\Psi\circ\Theta$,
constructed in Section~\ref{sec:bijection}, is a bijection
between $\NN_n$ and $\D_n$.
Corollary~\ref{cor:depth-suffix} and
Lemmas~\ref{lem:snr-tau}, \ref{lem:crossings-tree},
\ref{lem:lrcr-tau}, and~\ref{lem:cp-tau} show that, under
$\Omega\circ\Psi\circ\Theta$, the statistics
$(\nr,\sns,\sn_r,\mcr,\lmc,\lrcr,\cp)$ on $\NN_n$
correspond respectively to
$(\dep,\deps,\leaf_r,n+1-\leaf,\rdeg,\nrl,\gap)$
on $\T_n$.
Combining these correspondences with
Lemma~\ref{lem-sta-tree-dyck} gives the required
correspondences under $\Phi$, completing the proof.
\end{proof}
In particular, the identity $\mathsf{nr}(M) = \mathsf{h}(\Phi(M))$ from \eqref{eq-seven-statistic} establishes Conjecture~\ref{conj-Lv} for all $n \ge 1$, while the case $n = 0$ holds trivially.

For $M\in\NN_n$, let $\omega(M)\in\D_n$ be the Dyck path
obtained by reading $1,\ldots,2n$ from left to right and
writing $U$ at each opener and $D$ at each closer.
We call $\omega(M)$ the endpoint path of $M$.
The map $\omega$ is a bijection between $\NN_n$ and $\D_n$.

For a Dyck path $\nu$, let $\rev(\nu)$ denote the path
obtained by reversing its word and interchanging $U$ and $D$.
Recall that the classical zeta map $\zeta:\D_n\to\D_n$
satisfies
\[
\area(\zeta(\nu))=\dinv(\nu),
\qquad
\bounce(\zeta(\nu))=\area(\nu),
\]
see Haglund~\cite[Eq.~(3.57)]{HaglundBook}.
The zeta map admits a tree interpretation as a composition
of two Dyck path encodings; see
Ceballos, Fang, and M\"uhle~\cite{CeballosFangMuhle}
and Fang~\cite{Fang}.
This gives the following identity.

\begin{proposition}\label{prop:zeta-factorization}
For $n\geq1$ and $M\in\NN_n$, we have
\[
\zeta(\Phi(M))=\rev(\omega(M)).
\]
\end{proposition}

\begin{proof}
For $M\in \NN_n$, let $T=\Omega(\Psi(\Theta(M)))$, and let $d_j$ be
the number of children of vertex $j$ in $T$, for
$0\leq j\leq n$. From the tree interpretation of the map $\zeta$, the image is formed by listing the outdegrees of every vertex except the last in breadth-first order, where each listed outdegree $d_j$ contributes $U^{d_j}D$. Let $\overline T$ be constructed from $T$ by reversing the order of the children at each vertex. Following the convention of~\cite{CeballosFangMuhle,Fang}, siblings are arranged from right to left, so the steep encoding of $\overline T$ is $\Gamma(T)=\Phi(M)$. Hence its bounce encoding records the outdegrees of $T$ in the breadth-first order $0,1,\ldots,n-1$, producing
\[
\zeta(\Phi(M)) = U^{d_0}D U^{d_1}D \cdots U^{d_{n-1}}D.
\]
Setting $\tau=\Theta(M)$ and $q=\Psi(\tau)$, the definition of $\Omega$ yields
\[
d_j = \#\{k\in[n]:q_k=j\} = \#\{i\in[n]:\tau_i=n-j\}.
\]
For $1\leq k\leq n$, $d_{n-k}$ counts the arcs whose closers appear after exactly $k$ openers.
Consequently,
\[
\omega(M)
=U D^{d_{n-1}}U D^{d_{n-2}}\cdots U D^{d_0}.
\]
Reversing this word and interchanging $U$ and $D$, we obtain
\[
\rev(\omega(M))
=U^{d_0}D U^{d_1}D\cdots U^{d_{n-1}}D.
\]
This proves the identity.
\end{proof}

\begin{proof}[Proof of Theorem~\ref{thm:qt}]
The case $n=0$ is immediate. For $n\geq1$,
Theorem~\ref{thm:main-bijection}, the area--dinv formula,
and the symmetry of $C_n(q,t)$ give the first identity.

For the second identity, let $M^*$ be obtained by reversing
the vertex order of $M$. By the definitions of $F_M(s)$ and
$G_M(s)$, we have
\[
G_M(s)=F_{M^*}(n+1-s),
\]
and consequently $\pns(M)=\sns(M^*)$.
By the definition of $\omega$, we also have
$\omega(M^*)=\rev(\omega(M))$.
By Theorem~\ref{thm:main-bijection} and
Proposition~\ref{prop:zeta-factorization}, we obtain
\[
\pns(M)=\sns(M^*)=\area(\Phi(M^*))=\bounce(\zeta(\Phi(M^*)))=\bounce(\omega(M)).
\]
Moreover, using
$\area(\rev(\nu))=\area(\nu)$, these results give
\[
\begin{aligned}
\cp(M)
&=\dinv(\Phi(M))\\
&=\area(\zeta(\Phi(M)))\\
&=\area(\rev(\omega(M)))\\
&=\area(\omega(M)).
\end{aligned}
\]
Combining this with the area--bounce formula and the symmetry of $C_n(q,t)$ gives the second identity.
This completes the proof.
\end{proof}

\section{Joint distribution of seven statistics}
\label{sec:joint}

In this section, we determine the joint distribution of the seven
statistics in Theorem~\ref{thm:main-bijection} by recording the number
of children of each vertex in the corresponding rooted plane tree.
We then obtain a product formula for the distribution of \(\cp\)
with a prescribed level composition and refine it by fixing the
root composition.

\subsection{Level compositions and child-count coordinates}\label{subsec:level-compositions}

For \(M\in\NN_n\) with \(\nr(M)=h\), let
\(\ell_r=\#\{s\in[n]:F_M(s)=r\}\) for \(1\le r\le h\).
By Corollary~\ref{cor:depth-suffix}, \(\ell_r\) is the number
of vertices at depth \(r\) in \(T=\Omega(\Psi(\Theta(M)))\).
We call the resulting composition \(\lev(M)=(\ell_1,\ldots,\ell_h)\)
of \(n\) the \emph{level composition} of \(M\).

We write \(\ell=(\ell_1,\ldots,\ell_h)\models n\) for a composition
of \(n\) into positive parts. Let \(T\in\mathcal{T}_n\) be a rooted
plane tree with these level sizes.
Write \(v_{0,1}=0\) for the root and
\(v_{r,1},\ldots,v_{r,\ell_r}\) for the vertices at level \(r\)
from left to right.
For \(1\le r<h\) and \(1\le p\le\ell_r\), let \(c_{r,p}\)
denote the number of children of \(v_{r,p}\).
These nonnegative integers satisfy
\(\sum_{p=1}^{\ell_r}c_{r,p}=\ell_{r+1}\) for \(1\le r<h\).
We put \(\ell_0=1\), \(c_{0,1}=\ell_1\), and \(c_{h,p}=0\)
for \(1\le p\le\ell_h\).
Conversely, given \(\ell\) and \(c=(c_{r,p})\), we can uniquely
recover \(T\) by assigning the first \(c_{r,1}\) vertices at
level \(r+1\) to \(v_{r,1}\), the next \(c_{r,2}\) to
\(v_{r,2}\), and so on.

Let
\(\mathcal C(\ell)\) denote the set of all such arrays
\((c_{r,p})_{1\leq r<h,\ 1\leq p\leq\ell_r}\).
When \(h=1\), \(\mathcal C(\ell)\) consists of a single empty array.

The \emph{Iverson bracket} \([P]\) equals \(1\) if the statement \(P\) is true and \(0\) otherwise.
For the tree \(T\) represented by \((\ell,c)\), the identities~\eqref{eq-nr-sns-pns-tree} and~\eqref{eq-lmc-rdeg} give \(\nr(M)=\dep(T)=h\) and \(\lmc(M)=\rdeg(T)=\ell_1\). By~\eqref{eq-sns-dep} and~\eqref{eq-mcr-leaf}, we have
\[
\begin{aligned}
 \sns(M)&=\deps(T)=\sum_{i=1}^h(i-1)\ell_i,\\
 \mcr(M)&=n+1-\leaf(T)
       =1+\sum_{i=1}^{h-1}\sum_{p=1}^{\ell_i}
          [c_{i,p}>0].
\end{aligned}
\]
The initial \(1\) in the second expression accounts for the root.
Similarly, for \(1\leq r\leq h\),
\(\sn_r(M)=\leaf_r(T)=\sum_{j=1}^{\ell_r}[c_{r,j}=0]\),
where \(c_{h,j}=0\), as stipulated above. If \(r>h\), then
\(\sn_r(M)=\leaf_r(T)=0\).

To express \(\nrl(T)=\lrcr(M)\), we need the positions of the
sibling blocks. For \(1\leq r\leq h\) and
\(1\leq p\leq\ell_{r-1}\), put
\(s_{r,p}=\sum_{i=1}^{p-1}c_{r-1,i}\).
The children of \(v_{r-1,p}\) are exactly the vertices at level \(r\)
with indices \(s_{r,p}+1,\ldots,s_{r,p}+c_{r-1,p}\).
Hence, 
\[
 \lrcr(M)=\nrl(T)
 =\sum_{r=1}^{h}\sum_{p=1}^{\ell_{r-1}}
  \sum_{j=s_{r,p}+1}^{s_{r,p}+c_{r-1,p}-1}
  [c_{r,j}=0],
\]
where an empty inner sum is taken to be zero.
Let \(R_i(c)\) be the set of positions of the last children in
the nonempty sibling blocks at level \(i\), that is,
\[
 R_i(c)=\left\{\sum_{j=1}^{p}c_{i-1,j}:
  1\leq p\leq\ell_{i-1},\ c_{i-1,p}>0\right\}
 \qquad(1\leq i\leq h).
\]
Thus, we also have
\(\nrl(T) = \sum_{i=1}^h\sum_{p=1}^{\ell_i}[c_{i,p}=0][p\notin R_i(c)]\).
Let
\[
 B(\ell)=\sum_{i=1}^h\binom{\ell_i}{2},\qquad
 E(c)=\sum_{i=1}^{h-1}\sum_{p=1}^{\ell_i}(\ell_i-p)c_{i,p}.
\]
They give the contributions from the same depth and adjacent depths, respectively, to \(\gap(T)=\dinv(\Gamma(T))\) in Lemma~\ref{lem-sta-tree-dyck}. The next proposition gives a formula for  \(\cp(M)\).

\begin{proposition}\label{prop:cp-row}
For \(M\in\NN_n\) with coordinates \((\ell,c)\), we have \(\cp(M)=B(\ell)+E(c)\).
\end{proposition}

\begin{proof}
Let \(\nu=\Phi(M)\) with area sequence \((a_1,\ldots,a_n)\).
By Theorem~\ref{thm:main-bijection}, we have
\(\cp(M)=\dinv(\nu)\).
Since \(r-1\) occurs \(\ell_r\) times in the area sequence,
the number of pairs of equal entries is
\(B(\ell)=\sum_{r=1}^h\binom{\ell_r}{2}\).

It remains to count the pairs \((i,j)\) with \(i<j\) and
\(a_i=a_j+1\).
Suppose that the vertex corresponding to the \(i\)-th up-step
is a child of \(v_{r,p}\).
In preorder, the vertices at level \(r\) following this child
are precisely \(v_{r,p+1},\ldots,v_{r,\ell_r}\).
Thus, for each of the \(c_{r,p}\) children of \(v_{r,p}\),
there are exactly \(\ell_r-p\) choices for \(j\).
Summing over \(r\) and \(p\) gives \(E(c)\).
Hence we obtain the desired formula.
\end{proof}

\subsection{The joint generating function}
\label{subsec:sevenvar}

For fixed \(r\geq1\), define
\[
 J_{n,r}(x,y,z,q,t,u,v)
 =\sum_{M\in\NN_n}
 x^{\nr(M)}y^{\sn_r(M)}z^{\mcr(M)}
 q^{\cp(M)}t^{\sns(M)}u^{\lmc(M)}v^{\lrcr(M)}.
\]
The expressions in \((\ell,c)\) obtained in
Subsection~\ref{subsec:level-compositions} give the following formula.

\begin{theorem}\label{thm:sevenvar}
For every \(n\geq1\) and \(r\geq1\),
\begin{equation}\label{eq:sevenvar}
\begin{aligned}
 J_{n,r}(x,y,z,q,t,u,v)
 ={}&\sum_{\ell\models n}\sum_{c\in\mathcal C(\ell)}
 x^h y^{\sum_{i=1}^h\sum_{p=1}^{\ell_i}[i=r][c_{i,p}=0]}\\
 &\quad\times z^{1+\sum_{i=1}^{h-1}\sum_{p=1}^{\ell_i}[c_{i,p}>0]}
 q^{B(\ell)+E(c)}t^{\sum_{i=1}^h(i-1)\ell_i}\\
 &\quad\times u^{\ell_1}
 v^{\sum_{i=1}^h\sum_{p=1}^{\ell_i}[c_{i,p}=0][p\notin R_i(c)]}.
\end{aligned}
\end{equation}
\end{theorem}

\begin{proof}
Under the bijection \(\Omega\circ\Psi\circ\Theta\), each \(M\in\NN_n\) corresponds to a tree \(T\in\mathcal T_n\).
Group the trees in \(\mathcal T_n\) by their level composition \(\ell=(\ell_1,\ldots,\ell_h)\models n\).
For a given \(\ell\), each tree \(T\in\mathcal T_n\) is uniquely specified by \(c\in\mathcal C(\ell)\).
By Section~\ref{sec:statistics} and Proposition~\ref{prop:cp-row}, the matching \(M\) encoded by \((\ell,c)\) contributes
\[
 x^h y^{\leaf_r(T)} z^{n+1-\leaf(T)}
 q^{B(\ell)+E(c)} t^{\sum_{i=1}^h(i-1)\ell_i}
 u^{\ell_1} v^{\nrl(T)}.
\]
Substituting the expressions for \(\leaf_r(T)\), \(n+1-\leaf(T)\), and \(\nrl(T)\) from Subsection~\ref{subsec:level-compositions} gives the summand in~\eqref{eq:sevenvar}.
Summing over all \(\ell\models n\) and \(c\in\mathcal C(\ell)\) completes the proof.
\end{proof}

For example, for \(n=3\) and \(r=1\), we have
\[
\begin{aligned}
J_{3,1}(x,y,z,q,t,u,v)
={}&xy^3zq^3u^3v^2+x^2yz^2(qv+q^2)tu^2 +x^2z^2qt^2uv+x^3z^3t^3u.
\end{aligned}
\]
The five terms represent the five matchings in \(\NN_3\). Their coefficients add up to \(C_3=5\), while the powers of \(y\) and \(v\) encode \(\sn_1\) and \(\lrcr\), respectively.

As a consequence of Theorem~\ref{thm:sevenvar}, we obtain the distribution
of $\cp$ over nonnesting matchings with a prescribed level
composition.

\begin{corollary}\label{cor:fixed-level}
For every composition $\ell=(\ell_1,\ldots,\ell_h)\models n$,
we have
\begin{equation}\label{eq:fixed-level}
\sum_{\substack{M\in\NN_n\\ \lev(M)=\ell}}q^{\cp(M)}
=q^{B(\ell)}
\prod_{r=1}^{h-1}
\begin{bmatrix}
\ell_r+\ell_{r+1}-1\\
\ell_{r+1}
\end{bmatrix}_q.
\end{equation}
\end{corollary}

\begin{proof}
For fixed $\ell$, the rows of $c$ contribute independently.
By the $q$-binomial theorem, we have
\[
\sum_{\substack{c_1+\cdots+c_a=b\\c_i\geq0}}
q^{\sum_{i=1}^a(a-i)c_i}
=[x^b]\prod_{i=0}^{a-1}\frac{1}{1-q^ix}
=\begin{bmatrix}a+b-1\\b\end{bmatrix}_q.
\]
Applying this identity to each row and using
Proposition~\ref{prop:cp-row} gives the desired result.
\end{proof}

Multiplying \eqref{eq:fixed-level} by \(t^{\sum_{i=1}^h(i-1)\ell_i}\)
gives the term indexed by \(\ell\) in Haglund's expansion~\cite[Eq.~(3.10)]{HaglundBook}.

\subsection{Refinement by root and level compositions}

We next refine the crossing-pair enumerator by tracking both the root-subtree sizes and the level composition. Given a nonempty Dyck path \(\nu\in\D_n\), write \(\operatorname{touch}(\nu)\) for the composition of \(n\) formed by the semilengths of its consecutive components between returns to height zero. For \(M\in\NN_n\), set \(\rcomp(M)=\operatorname{touch}(\Phi(M))\). For \(\rcomp(M)=\alpha=(\alpha_1,\ldots,\alpha_k)\), each \(\alpha_j\) counts the vertices in the subtree rooted at the \(j\)-th child of the root. For compositions \(\alpha=(\alpha_1,\ldots,\alpha_k)\) and \(\ell=(\ell_1,\ldots,\ell_h)\) of \(n\geq1\), introduce the refined polynomial
\[
 K_{\alpha,\ell}(q)=
 \sum_{\substack{M\in\NN_n\\
       \rcomp(M)=\alpha,\ \lev(M)=\ell}}q^{\cp(M)}.
\]
When \(\lev(M)=\ell\), the area sequence contains \(\ell_r\) occurrences of \(r-1\). Each primitive component has precisely one \(0\), so \(K_{\alpha,\ell}(q)=0\) unless \(\alpha\) has \(k=\ell_1\) parts.

To establish this refinement, we use arrays whose entry \(a_{r,j}\) counts the vertices at depth \(r\) in the \(j\)-th root subtree.
Let \(\mathcal A(\alpha,\ell)\) be the set of nonnegative integer arrays
\(a=(a_{r,j})_{1\leq r\leq h,\,1\leq j\leq k}\) satisfying
\[
 a_{1,j}=1\quad(1\leq j\leq k),\qquad
 \sum_{j=1}^k a_{r,j}=\ell_r,\qquad
 \sum_{r=1}^h a_{r,j}=\alpha_j,
\]
and \(a_{r,j}=0\Longrightarrow a_{r+1,j}=0\) for \(1\leq r<h\).
For the contribution of offset pairs between distinct root subtrees,
introduce the auxiliary exponent
\(\chi(a)=\sum_{r=1}^{h-1}\sum_{1\leq j<i\leq k}a_{r,i}a_{r+1,j}\).
For \(a,b\geq0\), define the local Gaussian factor by
\(G_q(a,b)=\begin{bmatrix}a+b-1\\b\end{bmatrix}_q\) when \(a>0\),
with \(G_q(0,0)=1\) and \(G_q(0,b)=0\) when \(b>0\).

\begin{theorem}\label{thm:root-level}
For $k=\ell_1$, we have
\[
K_{\alpha,\ell}(q)=
q^{B(\ell)}
\sum_{a\in\mathcal A(\alpha,\ell)}
q^{\chi(a)}
\prod_{r=1}^{h-1}\prod_{j=1}^k
G_q(a_{r,j},a_{r+1,j}).
\]
\end{theorem}

\begin{proof}
Assuming \(k=\ell_1\), we decompose the Dyck path into its \(k\) primitive components \(\nu_1,\ldots,\nu_k\).
For a fixed array
\(a\in\mathcal A(\alpha,\ell)\), let \(a_{r,j}\) be the number of
area entries equal to \(r-1\) in component \(\nu_j\).  The row and
column sums express the prescribed level and root compositions.
The support condition says that a component cannot have vertices at a
level without having vertices at all preceding levels.

We count the choices of the components directly by the child-count
coordinates used in Proposition~\ref{prop:cp-row}.  For component \(j\), its level sizes are \((a_{1,j},\ldots,a_{h,j})\). Applying the fixed-level formula \eqref{eq:fixed-level} to this component yields
\[
q^{\sum_{r=1}^h\binom{a_{r,j}}2} \prod_{r=1}^{h-1} G_q(a_{r,j},a_{r+1,j}).
\]
The convention used in defining \(G_q\) handles levels missing from that component. Taking the product over all components captures all pairs within the same component. 

It remains to enumerate pairs of area entries belonging to distinct components.
Since every entry in component \(j\) precedes every entry in component
\(i\) when \(j<i\), equal entries across components contribute
\[
 \sum_{r=1}^h\sum_{1\leq j<i\leq k}
       a_{r,j}a_{r,i}
 =B(\ell)-\sum_{j=1}^k\sum_{r=1}^h\binom{a_{r,j}}2.
\]
The offset pairs across components contribute \(\chi(a)\): an entry
of value \(r\) in an earlier component and an entry of value \(r-1\)
in a later component form exactly such a pair, and their number is
the displayed sum defining \(\chi(a)\).  Combining the within- and
between-component contributions gives the factor \(q^{B(\ell)+\chi(a)}\)
and the product of Gaussian factors.  Summing over all admissible arrays
proves the theorem.
\end{proof}

Summing Theorem~\ref{thm:root-level} over all root compositions
\(\alpha\models n\) recovers the fixed-level formula
\eqref{eq:fixed-level}.  At \(q=1\), the independence of the
root subtrees also gives
\(\sum_{\ell\models n}K_{\alpha,\ell}(1)=\prod_{j=1}^{k}C_{\alpha_j-1}\)
for each fixed \(\alpha=(\alpha_1,\ldots,\alpha_k)\), with the usual convention for Catalan
numbers.

\section{The number \texorpdfstring{\(\nnr\)}{nnr} of maximum noncrossing submatchings}
\label{sec:nnr}

In this section, we further investigate the statistic \(\nnr\)
by considering two special cases, namely, \(\nr=2\) and
\(\nnr=1\). We first observe that \(\cp\) and \(\nnr\)
are complementary when \(\nr=2\).

\begin{corollary}\label{cor:nr-two}
For \(M\in\NN_n\) with \(\nr(M)=2\), we have
\begin{align}\label{eq-cp-nnr}
 \cp(M)+\nnr(M)=\binom{n}{2}.
\end{align}
Moreover, for \(n\geq2\),
\begin{align}\label{eq-cp-sns-nnr}
&\sum_{\substack{M\in\NN_n\\\nr(M)=2}}
 q^{\cp(M)}t^{\sns(M)}z^{\nnr(M)} =
 \sum_{k=1}^{n-1}
 q^{\binom{k}{2}+\binom{n-k}{2}}
 t^k z^{k(n-k)}
 \begin{bmatrix}n-1\\k\end{bmatrix}_{q/z}.
\end{align}
\end{corollary}

\begin{proof}
Since \(M\) is nonnesting, any two arcs of \(M\) are either
crossing or disjoint. When \(\nr(M)=2\), each pair of disjoint
arcs forms a maximum noncrossing submatching of \(M\).
This gives~\eqref{eq-cp-nnr}.
Furthermore, \(\nr(M)=2\) if and only if
\(\lev(M)=(n-k,k)\) for some \(1\leq k\leq n-1\).
In this case, \(\sns(M)=k\). By~\eqref{eq-cp-nnr}
and~\eqref{eq:fixed-level}, we have
\[
\begin{aligned}
 \sum_{\substack{M\in\NN_n\\\lev(M)=(n-k,k)}}
 q^{\cp(M)}t^{\sns(M)}z^{\nnr(M)} &=
 t^k z^{\binom{n}{2}}
 \sum_{\substack{M\in\NN_n\\\lev(M)=(n-k,k)}}
 (q/z)^{\cp(M)}\\
 &=
 q^{\binom{k}{2}+\binom{n-k}{2}}
 t^k z^{k(n-k)}
 \begin{bmatrix}n-1\\k\end{bmatrix}_{q/z}.
\end{aligned}
\]
Summing over \(k\) yields~\eqref{eq-cp-sns-nnr}, which completes the proof.
\end{proof}

Setting \(q=z=1\) in Corollary~\ref{cor:nr-two} gives
\[
 \sum_{\substack{M\in\NN_n\\\nr(M)=2}}
 t^{\sns(M)}=(1+t)^{n-1}-1.
\]
In particular, the number of nonnesting matchings
\(M\in\NN_n\) with \(\nr(M)=2\) is \(2^{n-1}-1\).

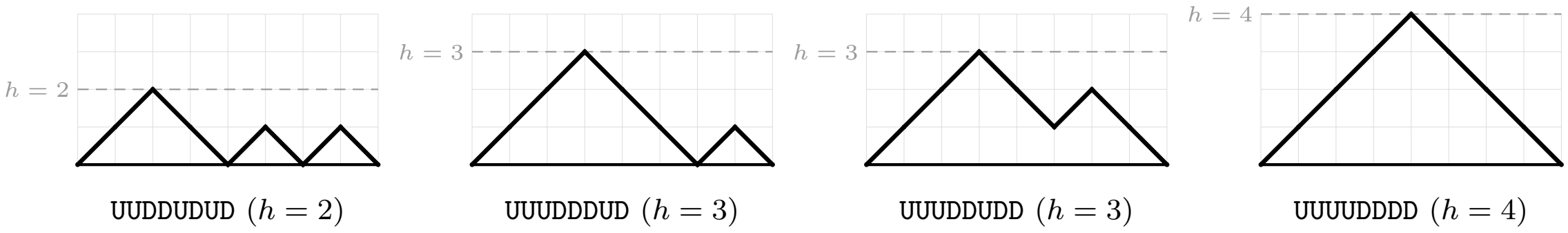
\begin{figure}[htbp]
  \centering
  \begin{tikzpicture}[scale=0.36, every node/.style={font=\scriptsize}]
    \begin{scope}[shift={(0,0)}]
      \draw[step=1, gray!25, very thin] (0,0) grid (8,4);
      \draw[thick] (0,0) -- (8,0);
      \draw[densely dashed, gray!80] (0,2) -- (8,2);
      \node[left, gray!80, font=\tiny, inner sep=2pt] at (0,2) {$h=2$};
      \draw[very thick] (0,0) -- (1,1) -- (2,2) -- (3,1) -- (4,0) -- (5,1) -- (6,0) -- (7,1) -- (8,0);
      \foreach \p in {(0,0),(1,1),(2,2),(3,1),(4,0),(5,1),(6,0),(7,1),(8,0)} {
        \fill \p circle (1.8pt);
      }
      \node[below=5pt] at (4,0) {\texttt{UUDDUDUD} ($h=2$)};
    \end{scope}

    \begin{scope}[shift={(10.5,0)}]
      \draw[step=1, gray!25, very thin] (0,0) grid (8,4);
      \draw[thick] (0,0) -- (8,0);
      \draw[densely dashed, gray!80] (0,3) -- (8,3);
      \node[left, gray!80, font=\tiny, inner sep=2pt] at (0,3) {$h=3$};
      \draw[very thick] (0,0) -- (1,1) -- (2,2) -- (3,3) -- (4,2) -- (5,1) -- (6,0) -- (7,1) -- (8,0);
      \foreach \p in {(0,0),(1,1),(2,2),(3,3),(4,2),(5,1),(6,0),(7,1),(8,0)} {
        \fill \p circle (1.8pt);
      }
      \node[below=5pt] at (4,0) {\texttt{UUUDDDUD} ($h=3$)};
    \end{scope}

    \begin{scope}[shift={(21,0)}]
      \draw[step=1, gray!25, very thin] (0,0) grid (8,4);
      \draw[thick] (0,0) -- (8,0);
      \draw[densely dashed, gray!80] (0,3) -- (8,3);
      \node[left, gray!80, font=\tiny, inner sep=2pt] at (0,3) {$h=3$};
      \draw[very thick] (0,0) -- (1,1) -- (2,2) -- (3,3) -- (4,2) -- (5,1) -- (6,2) -- (7,1) -- (8,0);
      \foreach \p in {(0,0),(1,1),(2,2),(3,3),(4,2),(5,1),(6,2),(7,1),(8,0)} {
        \fill \p circle (1.8pt);
      }
      \node[below=5pt] at (4,0) {\texttt{UUUDDUDD} ($h=3$)};
    \end{scope}

    \begin{scope}[shift={(31.5,0)}]
      \draw[step=1, gray!25, very thin] (0,0) grid (8,4);
      \draw[thick] (0,0) -- (8,0);
      \draw[densely dashed, gray!80] (0,4) -- (8,4);
      \node[left, gray!80, font=\tiny, inner sep=2pt] at (0,4) {$h=4$};
      \draw[very thick] (0,0) -- (1,1) -- (2,2) -- (3,3) -- (4,4) -- (5,3) -- (6,2) -- (7,1) -- (8,0);
      \foreach \p in {(0,0),(1,1),(2,2),(3,3),(4,4),(5,3),(6,2),(7,1),(8,0)} {
        \fill \p circle (1.8pt);
      }
      \node[below=5pt] at (4,0) {\texttt{UUUUDDDD} ($h=4$)};
    \end{scope}
  \end{tikzpicture}
  \caption{All rushed Dyck paths of semilength $n=4$.}
  \label{fig:rushed-n4}
\end{figure}

We next consider nonnesting matchings with a unique maximum
noncrossing submatching. These matchings are closely related
to a class of Dyck paths studied by Bacher~\cite{Bacher}.
A Dyck path of height \(h\) is called \emph{rushed} if it
begins with \(h\) consecutive up-steps and never visits
height \(h\) again. 
For $n=4$, Figure~\ref{fig:rushed-n4} illustrates all four rushed Dyck paths.

\begin{proposition}\label{prop:rushed}
For \(n\geq1\), the bijection \(\Phi\) restricts to a
bijection between nonnesting matchings \(M\in\NN_n\)
with \(\nnr(M)=1\) and rushed Dyck paths of semilength \(n\).
\end{proposition}

\begin{proof}
For $M\in \NN_n$, let \(\nu=\Phi(M)\) with \(\h(\nu) = h\) and area sequence
\((a_1,\ldots,a_n)\). Associate arc \(n+1-v\) with the up-step
entering vertex \(v\). By the proofs of Lemmas~\ref{lem:cp-tau}
and~\ref{lem-sta-tree-dyck}, two arcs cross exactly when their
area entries form a pair counted by \(\dinv\). Since equal entries
form such a pair, a noncrossing submatching of maximum size \(h\)
must select each value \(0,\ldots,h-1\) once. For \(0\leq k<h-1\),
the selected \(k+1\) cannot precede the selected \(k\), as these
two entries would also form such a pair. Conversely, each subsequence
\(0,1,\ldots,h-1\) gives \(h\) pairwise noncrossing arcs.
Thus \(\nnr(M)\) is the number
of occurrences of \(0,1,\ldots,h-1\) as a subsequence of
\((a_1,\ldots,a_n)\).

Since \(a_1=0\) and \(a_{i+1}\leq a_i+1\), the first occurrences of
\(0,\ldots,h-1\) form such a subsequence. For \(0\leq k<h-1\), the first
\(k+1\) is immediately preceded by a \(k\). If this were not the first
\(k\), we could choose it instead. A second occurrence of \(h-1\)
would also give another choice. Thus uniqueness forces
\(a_i=i-1\) for \(1\leq i\leq h\) and \(a_i<h-1\)
for \(h<i\leq n\). Conversely, these conditions force the subsequence
to end at position \(h\), fixing all its positions. The conditions are
equivalent to \(\nu\) being
rushed, completing the proof.
\end{proof}

We further determine the joint distribution of \(\cp\)
and \(\sns\) on nonnesting matchings with a unique maximum
noncrossing submatching.

\begin{theorem}\label{thm:unique-nnr}
For \(n\geq1\), we have
\[
\begin{aligned}
\sum_{\substack{M\in\NN_n\\\nnr(M)=1}}
 q^{\cp(M)}t^{\sns(M)} =
 \sum_{\substack{\ell=(\ell_1,\ldots,\ell_h)\models n\\
                  \ell_h=1}}
 q^{B(\ell)+n-h}
 t^{\sum_{i=1}^h(i-1)\ell_i}
 \prod_{i=1}^{h-1}
 \begin{bmatrix}
 \ell_i+\ell_{i+1}-2\\
 \ell_{i+1}-1
 \end{bmatrix}_q.
\end{aligned}
\]
\end{theorem}

\begin{proof}
Fix a level composition \(\ell=(\ell_1,\ldots,\ell_h)\models n\), and let \(M\in\NN_n\) satisfy \(\lev(M)=\ell\).
By Proposition~\ref{prop:rushed}, \(\nnr(M)=1\) precisely when \(\Phi(M)\) is a rushed path.
Under \(\Gamma\), this is equivalent to requiring the associated rooted plane tree to have a unique vertex at depth \(h\), with the leftmost vertex at each depth \(i<h\) having at least one child.

Equivalently, \(\ell_h=1\) and \(c_{i,1}\geq1\) for \(1\leq i<h\).
Replacing \(c_{i,1}\) by \(c_{i,1}-1\), the contribution
of row \(i\) becomes
\[
 q^{\ell_i-1}
 \begin{bmatrix}
 \ell_i+\ell_{i+1}-2\\
 \ell_{i+1}-1
 \end{bmatrix}_q,
\]
by the same argument as in~\eqref{eq:fixed-level}.
Since \(\ell_h=1\), we have
\(\sum_{i=1}^{h-1}(\ell_i-1)=n-h\).
Multiplying these row contributions and using \(\sns(M)=\sum_{i=1}^h(i-1)\ell_i\), we obtain the desired formula by summing over all level compositions with \(\ell_h=1\).
\end{proof}

Combining Proposition~\ref{prop:rushed} and
Theorem~\ref{thm:unique-nnr} with
Theorem~\ref{thm:main-bijection}, we also obtain the
joint distribution of \(\dinv\) and \(\area\) on rushed
Dyck paths.

\section*{Acknowledgements}
The work of Philip B. Zhang was supported by the National Natural Science
Foundation of China (Grant No. 12171362) and Natural Science Foundation of
Tianjin Municipality (Grant No. 25JCY-BJC00430).

\section*{Declaration of AI Use}
The authors used AI tools to compute examples, to develop ideas further and to improve the writing. The authors take full responsibility for the content of this paper.

\end{document}